\documentclass[11pt,a4paper,twoside]{article}
\usepackage[T1]{fontenc}
\usepackage{lmodern}
\usepackage{amsmath,amssymb,amsthm,mathtools}
\usepackage[a4paper,textwidth=15.2cm,textheight=23cm,centering]{geometry}
\usepackage{titlesec}
\usepackage{fancyhdr}
\usepackage{enumitem}
\usepackage[hidelinks]{hyperref}

\fancypagestyle{plain}{\fancyhf{}\fancyfoot[C]{\small\thepage}}

\titleformat{\section}{\centering\large\bfseries}{\thesection.}{0.5em}{}
\titlespacing*{\section}{0pt}{2.2ex plus .5ex}{1.2ex}
\titleformat{\subsection}{\bfseries}{\thesubsection.}{0.5em}{}
\titlespacing*{\subsection}{0pt}{1.8ex plus .5ex}{0.8ex}

\newtheoremstyle{scit}{\topsep}{\topsep}{\itshape}{}{\scshape}{.}{.5em}{}
\newtheoremstyle{scup}{\topsep}{\topsep}{\normalfont}{}{\scshape}{.}{.5em}{}
\theoremstyle{scit}
\newtheorem{theorem}{Theorem}[section]
\newtheorem{proposition}[theorem]{Proposition}
\newtheorem{lemma}[theorem]{Lemma}

\newtheorem*{theoremA}{Theorem A}
\theoremstyle{scup}

\numberwithin{equation}{section}

\newcommand{\F}{\mathbb{F}}
\newcommand{\Z}{\mathbb{Z}}
\newcommand{\Kl}{\mathrm{Kl}}
\newcommand{\sumstar}{\sideset{}{^{*}}\sum}
\DeclarePairedDelimiter{\abs}{\lvert}{\rvert}
\newcommand{\ov}[1]{\overline{#1}}

\begin{document}
\thispagestyle{plain}

\begin{center}
{\LARGE\bfseries An improvement of the logarithmic factor in\\[1mm] Kuznetsov's bound for sums of Kloosterman sums\par}
\vspace{5mm}
{\large\scshape Keiju Sono}$^{*}$
\end{center}
\vspace{2mm}

{\small
\leftskip=2.2em \rightskip=2.2em
\noindent{\scshape Abstract.}
Let $m,n$ be fixed positive integers. In 1980 Kuznetsov proved that the sum
$\sum_{c\le x}S(m,n;c)/c$ is $\ll x^{1/6}(\log x)^{1/3}$, and this has remained the best known bound in the $x$-aspect. We
improve the logarithmic factor and show that
\[
\sum_{c\le x}\frac{S(m,n;c)}{c}\ll_{m,n}x^{1/6}(\log x)^{\frac{\kappa-1}{3}},\qquad\kappa=\frac{8}{3\pi},
\]
so that the logarithm can be removed; here $(\kappa-1)/3=-0.0503\ldots$. In Kuznetsov's argument the logarithm comes
from the moduli close to $x$, which are estimated by the Weil bound, and the divisor function in that bound has mean
value $\log x$. We prove that the mean value of $\abs{S(a,1;c)}/\sqrt c$ over short intervals is
$\ll(\log x)^{\kappa-1}$, where $\kappa$ is the Sato--Tate mean of $\abs{2\cos\theta}$. The proof uses Shiu's theorem
on multiplicative functions in short intervals and Katz's vertical Sato--Tate law. The exponent $\frac16$ is not
changed.

\medskip
\noindent\emph{Keywords:} Kloosterman sums; sums of Kloosterman sums; Linnik--Selberg conjecture; Kuznetsov formula;
Sato--Tate distribution; multiplicative functions in short intervals; Shiu's theorem.

\smallskip
\noindent\emph{2020 Mathematics Subject Classification:} 11L05, 11F72, 11N37, 11T23.
\par}

{\renewcommand{\thefootnote}{}\footnotetext{$^{*}$This paper was prepared with the assistance of Claude (Anthropic); see the Declaration of AI use at the end.}}

\section{Introduction}
\subsection{Sums of Kloosterman sums and the Linnik--Selberg conjecture}
For integers $m,n$ and $c\ge1$ the Kloosterman sum is
\[
S(m,n;c)=\sumstar_{x\bmod c}e\Big(\frac{mx+n\ov x}{c}\Big),\qquad e(t)=e^{2\pi it},
\]
where $\sum^*$ runs over the residue classes prime to $c$ and $\ov x$ denotes the inverse of $x$ modulo $c$. Weil's bound [15]
\begin{equation}\label{eq:weil}
\abs{S(m,n;c)}\le\tau(c)\,(m,n,c)^{1/2}\,c^{1/2}
\end{equation}
is essentially sharp for individual sums. Linnik [7] and Selberg [10] conjectured that there is further cancellation
in the sum over the modulus: for fixed $m,n\ge1$,
\[
\sum_{c\le x}\frac{S(m,n;c)}{c}\ll_{\varepsilon}x^{\varepsilon}.
\]
The Weil bound alone gives $x^{1/2}\log x$. Kuznetsov [6] used his trace formula, and the fact that
$\mathrm{SL}_2(\Z)$ has no exceptional Laplace eigenvalues, to prove
\begin{equation}\label{eq:kuz}
\sum_{c\le x}\frac{S(m,n;c)}{c}\ll_{m,n}x^{1/6}(\log x)^{1/3}.
\end{equation}
Sarnak and Tsimerman [9] treated the uniformity in $m,n$ and corrected the uniform form of the conjecture; Steiner [12]
considered twisted versions. The exponent $\frac16$ has not been improved. As explained in [9], going below it
requires cancellation in sums such as
\[
\sum_{t_j\sim x^{1/3}}\frac{\abs{\rho_j(1)}^2}{\cosh(\pi t_j)}\,x^{it_j}.
\]
We are concerned here only with the factor $(\log x)^{1/3}$.

\subsection{The main result}
Throughout this paper, we put $\kappa=8/(3\pi)=0.8488\ldots$.

\begin{theoremA}[Theorem 5.3]
For fixed integers $m,n\ge1$,
\[
\sum_{c\le x}\frac{S(m,n;c)}{c}\ll_{m,n}x^{1/6}(\log x)^{\frac{\kappa-1}{3}},\qquad\frac{\kappa-1}{3}=-0.05039\ldots.
\]
In particular $\sum_{c\le x}S(m,n;c)/c\ll_{m,n}x^{1/6}$.
\end{theoremA}

Kuznetsov's bound \eqref{eq:kuz} has been the best known bound in $x$ for more than forty years, and as far as we know
Theorem A is the first improvement of it. The gain is only in the power of $\log x$, but the logarithm is not merely
removed: the bound is $o(x^{1/6})$.

\subsection{The origin of the factor \texorpdfstring{$(\log x)^{1/3}$}{(log x)\^{}(1/3)} in Kuznetsov's argument}
It is enough to bound the sum over $x\le c<2x$. Let $\psi$ be a smooth weight, equal to $1$ on $[x,2x]$ and to $0$
outside $[x-T,2x+T]$. The Kuznetsov formula gives
\begin{equation}\label{eq:smooth}
\sum_{c}\frac{S(m,n;c)}{c}\,\psi(c)\ll\Big(\frac xT\Big)^{1/2},
\end{equation}
and the difference between the smoothed and the sharp sums is at most
\begin{equation}\label{eq:edge}
\sum_{x-T<c\le x+T}\frac{\abs{S(m,n;c)}}{c}+\sum_{2x-T<c\le 2x+T}\frac{\abs{S(m,n;c)}}{c}\ll\frac{T}{\sqrt x}\,L,
\end{equation}
where $L$ is the mean value of $\abs{S(m,n;c)}/\sqrt c$ over these short intervals. With $T=x^{2/3}L^{-2/3}$ one gets
$x^{1/6}L^{1/3}$. The Weil bound gives $L\ll\log x$, the mean value of the divisor function, and hence
\eqref{eq:kuz}. We show that one may take $L=(\log x)^{\kappa-1}$.

\subsection{The Sato--Tate mean of Kloosterman sums and a bound in short intervals}
Write $\Kl(a,c)=S(a,1;c)/\sqrt c$. For a prime $p\nmid a$, $\Kl(a,p)=2\cos\theta_p(a)$, and by Katz's vertical
Sato--Tate law [5] the angles $\theta_p(a)$, $a\in\F_p^\times$, are equidistributed with respect to
$\frac2\pi\sin^2\theta\,d\theta$. The mean of $\abs{2\cos\theta}$ for this measure is
$\frac4\pi\int_0^\pi\abs{\cos\theta}\sin^2\theta\,d\theta=\kappa$, whereas the Weil bound uses $2$. For squarefree $c$,
$\abs{\Kl(a,c)}$ is a product of such factors (Lemma 2.1), and replacing $2$ by $\kappa$ at every prime turns the mean
value $\log x$ of $2^{\omega(c)}$ into $(\log x)^{\kappa-1}$.

Fouvry and Michel [3] studied $\sum_{c\le X}\abs{\Kl(1,c)}$; their upper bound had a loss involving $\log\log X$
(see [16]). Xi [16] recently proved, with a density version of the upper bound sieve,
\begin{equation}\label{eq:xi}
\sum_{c\le X}\abs{\Kl(1,c)}\asymp X(\log X)^{\kappa-1}.
\end{equation}
For \eqref{eq:edge} we need this upper bound in intervals of length about $X^{2/3}$. In Lemma 3.2 we show that for
$0<\eta<\frac12$ and $X^{1/2+\eta}\le H\le X$,
\[
\sum_{\substack{X<c\le X+H\\(c,au)=1}}\frac{\abs{S(a\ov u^{\,2},1;c)}}{\sqrt c}\ll_\eta H(\log X)^{\kappa-1}
\]
uniformly in the non-zero integers $a,u$, where $\ov u$ is the inverse of $u$ modulo $c$; the twist by $u$ is needed
for the moduli $c$ with $(c,mn)>1$. For squarefree $c$ the range $H\ge X^{\eta}$ suffices (Proposition 3.1). The proof
does not use the sieve of [16]. We write $c=be$ with $b\le H^{1/3}$ the product of the smallest prime factors of $c$. The factors of $\abs{\Kl}$ at
$p\mid b$ depend only on $e\bmod b$, and Shiu's theorem [11] bounds the number of $e$ in a residue class modulo $b$
independently of the class. This allows us to average over the classes, which gives $\kappa+O(p^{-\delta})$ at each
$p\mid b$.

\subsection{Further comments}
(a) In [9, Prop.~5] the bound \eqref{eq:smooth} is stated with a factor $(xmn)^{\varepsilon}$, uniformly in $m,n$, for
$x^{1/3}\le T\le x^{2/3}$. We need it without $x^{\varepsilon}$, and for $T$ slightly larger than $x^{2/3}$, so we give a
proof for fixed $m,n$ and $1\le T\le x/3$ (Proposition 4.4). Since $4\pi\sqrt{mn}/c\asymp1/x$, only the power series of
the Bessel functions is needed. The bound is presumably implicit in [6].

(b) By the lower bound in \eqref{eq:xi}, $(\log X)^{\kappa-1}$ is the true order of the mean value, at least over long
ranges. Thus $(\kappa-1)/3$ is the limit of the argument as long as the moduli near $x$ are estimated in absolute
value.

\paragraph{Organization of the paper.}
The bound in short intervals is proved in Section~3, the bound \eqref{eq:smooth} in Section~4, and Theorem A in
Section~5.

\paragraph{Notation.}
$p$ and $q$ denote primes. $P^+(b)$ is the largest prime factor of $b$, with $P^+(1)=1$. $\omega(c)$ is the number of
distinct prime factors of $c$ and $\tau(c)$ the number of positive divisors of $c$. For a prime
$p$ and $t\in\F_p$ we write $K_p(t)=S(t,1;p)/\sqrt p$. $f\ll g$ and $f=O(g)$ mean $\abs f\le Cg$ for a constant $C$;
subscripts show what $C$ depends on.

\section{Preliminaries}
\subsection{Kloosterman sums}
We use the following standard facts [4, \S11.7]. For $(t,c)=1$,
\begin{equation}\label{eq:move}
S(\alpha t,\beta;c)=S(\alpha,\beta t;c).
\end{equation}
For $c=c_1c_2$ with $(c_1,c_2)=1$ (twisted multiplicativity),
\begin{equation}\label{eq:twisted}
S(\alpha,\beta;c_1c_2)=S(\alpha\ov{c_2},\beta\ov{c_2};c_1)\,S(\alpha\ov{c_1},\beta\ov{c_1};c_2),
\end{equation}
where $\ov{c_2}$ is the inverse of $c_2$ modulo $c_1$ and $\ov{c_1}$ that of $c_1$ modulo $c_2$. The Weil bound
\eqref{eq:weil} holds for all $\alpha,\beta,c$ [4, Cor.~11.12]. In particular $K_p(t)\in[-2,2]$ for $p\nmid t$.

\begin{lemma}\label{lem:factor}
Let $c$ be squarefree and let $A$ be a residue class modulo $c$ with $(A,c)=1$. Then
\[
\frac{\abs{S(A,1;c)}}{\sqrt c}=\prod_{p\mid c}\Big|K_p\big(A\,\ov{(c/p)}^{\,2}\big)\Big|,
\]
where $\ov{(c/p)}$ is the inverse of $c/p$ modulo $p$.
\end{lemma}

\begin{proof}
By \eqref{eq:twisted} and \eqref{eq:move}, for $(c_1,c_2)=1$,
\begin{equation}\label{eq:split}
S(A,1;c_1c_2)=S(A\ov{c_2},\ov{c_2};c_1)\,S(A\ov{c_1},\ov{c_1};c_2)=S(A\ov{c_2}^{\,2},1;c_1)\,S(A\ov{c_1}^{\,2},1;c_2).
\end{equation}
Take $c_1=p$, $c_2=c/p$ and use induction on $\omega(c)$. For a prime $q\mid c/p$ the argument of the factor at $q$
becomes $A\ov p^{\,2}\,\ov{(c/(pq))}^{\,2}=A\,\ov{(c/q)}^{\,2}$.
\end{proof}

\subsection{The vertical Sato--Tate law}
Because of the squares in Lemma \ref{lem:factor}, we need averages of $\abs{K_p}$ over cosets of the squares.

\begin{lemma}\label{lem:vertical}
There are absolute constants $\delta>0$ and $C_0$ such that for every prime $p$ and every $t_0\in\F_p^\times$,
\[
E_p(t_0):=\frac1{p-1}\sum_{t\in\F_p^\times}\abs{K_p(t_0t^2)}\le\kappa+C_0p^{-\delta}.
\]
\end{lemma}

\begin{proof}
Let $p>2$. As $t$ runs over $\F_p^\times$, $t_0t^2$ runs twice over the coset $t_0(\F_p^\times)^2$, so $E_p(t_0)$
depends only on the class of $t_0$ modulo squares. For $t_0=1$ the bound, with $\delta=\frac14$, is
[3, Lemme 2.4], and the general case is stated in [16, Lemma 3.2]. Since we need the bound uniformly in $t_0$, we
sketch a proof with $\delta=\frac16$.

Write $K_p(t)=2\cos\theta_p(t)$ with $\theta_p(t)\in[0,\pi]$. Katz [5] showed that the Kloosterman sheaf
$\mathcal{K}l_2$ on $\mathbb{G}_m$ is lisse of rank two, pure of weight zero after normalization, tame at $0$, has
Swan conductor $1$ at $\infty$, and has geometric monodromy group $\mathrm{SL}_2$. Its pull-back by the finite étale
map $t\mapsto t_0t^2$ has as geometric monodromy group a closed subgroup of finite index in $\mathrm{SL}_2$, hence
$\mathrm{SL}_2$ itself, since $\mathrm{SL}_2$ is connected. For $j\ge1$ the representation $\mathrm{Sym}^j$ is
irreducible and non-trivial, so the Grothendieck--Lefschetz trace formula, Deligne's theorem [1] and the
Euler--Poincaré formula give
\[
\sum_{t\in\F_p^\times}U_j\big(\cos\theta_p(t_0t^2)\big)\ll(j+1)\sqrt p,\qquad
U_j(\cos\theta)=\frac{\sin(j+1)\theta}{\sin\theta},
\]
with an absolute implied constant; in particular it does not depend on $t_0$. The function
$\theta\mapsto\abs{2\cos\theta}$ is Lipschitz. By Jackson's theorem [8, Ch.~4] there is, for each $k\ge1$, a cosine
polynomial of degree $k$ with bounded coefficients that approximates it uniformly within $O(1/k)$. Since
$\cos j\theta=\frac12(U_j-U_{j-2})(\cos\theta)$, this polynomial is a combination of $U_0,\dots,U_k$ with bounded
coefficients, and its $U_0$-coefficient, which is its integral against the Sato--Tate measure, is $\kappa+O(1/k)$.
Hence $E_p(t_0)=\kappa+O(1/k+k^2p^{-1/2})$, and $k=p^{1/6}$ gives the claim for $p>2$. The case $p=2$ follows from
$E_2\le2$ by taking $C_0$ large.
\end{proof}

We put $h(p)=\min(2,\kappa+C_0p^{-\delta})$ and extend $h$ multiplicatively to squarefree integers. By Mertens'
theorem, for $y\ge2$,
\begin{equation}\label{eq:mertens}
\sum_{p\le y}\frac{h(p)}p=\kappa\log\log y+O(1),\qquad\prod_{p\le y}\Big(1+\frac{h(p)}p\Big)\ll(\log y)^{\kappa}.
\end{equation}

\subsection{Shiu's theorem}
\begin{lemma}[Shiu {[11, Thm.~1]}]\label{lem:shiu}
Let $f\ge0$ be a multiplicative function with $f(p^l)\le A_1^l$ for all $p$ and $l\ge1$, and $f(n)\le A_2(\varepsilon)n^{\varepsilon}$
for every $\varepsilon>0$. Let $0<\alpha,\beta<\frac12$. Then for $x^{\beta}\le y\le x$, $k\le y^{1-\alpha}$ and
$(r,k)=1$,
\[
\sum_{\substack{x-y<n\le x\\ n\equiv r\ (\mathrm{mod}\ k)}}f(n)\ll\frac{y}{\varphi(k)}\,\frac1{\log x}\,
\exp\Big(\sum_{\substack{p\le x\\p\nmid k}}\frac{f(p)}p\Big),
\]
where the implied constant depends only on $A_1$, the function $A_2$, $\alpha$ and $\beta$.
\end{lemma}

\section{The average of Kloosterman sums in short intervals}
\subsection{Squarefree moduli: Shiu's theorem and vertical averages}
\begin{proposition}\label{prop:sqfree}
Let $0<\eta<1$. There is $C_1=C_1(\eta)$ such that for all non-zero integers $a,u$, all sufficiently large $X$ and all
$X^{\eta}\le H\le X$,
\[
\Sigma:=\sum_{\substack{X<c\le X+H\\(c,au)=1}}\mu^2(c)\,\frac{\abs{S(a\ov u^{\,2},1;c)}}{\sqrt c}\le C_1H(\log X)^{\kappa-1}.
\]
\end{proposition}

\begin{proof}
Put $A=a\ov u^{\,2}$ and $B=H^{1/3}$.

\textit{Step 1: splitting $c$.} Let $c$ be a modulus in $\Sigma$, with prime factors $p_1<\dots<p_r$. Let $j\ge0$ be the
largest index with $p_1\cdots p_j\le B$, and put
\[
b=p_1\cdots p_j,\qquad e=c/b,\qquad w_b=\max\big(P^+(b),B/b\big).
\]
Then:
\begin{enumerate}[label=(\roman*)]
\item $b\le B$, $b$ is squarefree and $(b,au)=1$;
\item $e$ lies in $I_b:=(X/b,(X+H)/b]$, $e$ is squarefree, and every prime factor of $e$ exceeds $w_b$.
\end{enumerate}
Here $e>1$ since $c>X\ge B$, and $p_{j+1}>B/b$ by the maximality of $j$. The map $c\mapsto(b,e)$ is injective.

\textit{Step 2: the factors.} By Lemma \ref{lem:factor} and $c/p=(b/p)e$ for $p\mid b$,
\[
\frac{\abs{S(A,1;c)}}{\sqrt c}\le\Phi_b(e)\,2^{\omega(e)},\qquad
\Phi_b(e):=\prod_{p\mid b}\Big|K_p\big(A\,\ov{(b/p)}^{\,2}\,\ov e^{\,2}\big)\Big|,
\]
the factors at $p\mid e$ being bounded by $2$. Since every prime factor of $e$ exceeds $w_b\ge P^+(b)$, we have
$(e,b)=1$. Thus $\Phi_b(e)$ depends only on $e\bmod b$, and grouping the $e$
according to their reduced class $\rho$ modulo $b$ we get
\begin{equation}\label{eq:grouped}
\Sigma\le\sum_{b\le B}\ \sumstar_{\rho\bmod b}\Phi_b(\rho)\,S_b(\rho),\qquad
S_b(\rho)=\sum_{\substack{e\in I_b\\ e\equiv\rho\ (\mathrm{mod}\ b)}}f_{w_b}(e),
\end{equation}
where $f_w(e)=\mu^2(e)\,2^{\omega(e)}$ if all prime factors of $e$ exceed $w$, and $f_w(e)=0$ otherwise.

\textit{Step 3: Shiu's theorem.} Since $f_w(p^l)\le2^l$ and $f_w(e)\le\tau(e)$, Lemma \ref{lem:shiu} applies with
constants independent of $w$. Take $x=(X+H)/b$, $y=H/b$ and
$k=b$. Since $b\le B=H^{1/3}$, we have $y\ge H^{2/3}\ge X^{2\eta/3}\ge x^{\eta/2}$ for large $X$, and $k\le H^{1/3}\le
y^{1/2}$; so Lemma \ref{lem:shiu} applies with $\beta=\eta/2$ and $\alpha=\frac14$. Since $\log x\asymp\log X$ and
$\sum_{w<p\le x}2/p\le2\log(\log X/\log w)+O(1)$, we get, uniformly in $\rho$,
\[
S_b(\rho)\ll\frac{H}{b\,\varphi(b)}\cdot\frac{\log X}{(\log w_b)^2}.
\]

\textit{Step 4: averaging over residue classes.} Since $\Phi_b\ge0$ and the bound of Step 3 does not depend on
$\rho$, \eqref{eq:grouped} gives
\[
\Sigma\ll H\log X\sum_{b\le B}\frac{\mu^2(b)}{b(\log w_b)^2}\cdot\frac1{\varphi(b)}\sumstar_{\rho\bmod b}\Phi_b(\rho).
\]
By the Chinese remainder theorem and Lemma \ref{lem:vertical} (with $t=\ov\rho\bmod p$),
\[
\frac1{\varphi(b)}\sumstar_{\rho\bmod b}\Phi_b(\rho)=\prod_{p\mid b}E_p\big(A\,\ov{(b/p)}^{\,2}\big)\le h(b);
\]
note that $A\,\ov{(b/p)}^{\,2}\ne0$ in $\F_p$ since $(b,au)=1$. Therefore
\[
\Sigma\ll H\log X\cdot\Sigma',\qquad\Sigma'=\sum_{b\le B}\frac{\mu^2(b)h(b)}{b(\log w_b)^2}.
\]

\textit{Step 5: the sum over $b$.} Let $L=\log B=\frac13\log H\ge\frac\eta3\log X$. We show $\Sigma'\ll L^{\kappa-2}$.

If $b\le B^{1/2}$, then $w_b\ge B/b\ge B^{1/2}$, so by \eqref{eq:mertens} these $b$ contribute
\[
\le4L^{-2}\sum_{b\le B}\frac{\mu^2(b)h(b)}{b}\ll L^{\kappa-2}.
\]

If $B^{1/2}<b\le B$, write $b=b'p$ with $p=P^+(b)$; then $w_b\ge p$, $P^+(b')<p$ and $b'>B^{1/2}/p$. These $b$
contribute at most
\[
\sum_{p\le B}\frac{h(p)}{p(\log p)^2}\sum_{\substack{b'>B^{1/2}/p\\P^+(b')<p}}\frac{\mu^2(b')h(b')}{b'}.
\]
We bound the inner sum by Rankin's method with $\sigma=1/\log p$. For $q<p$ we have
$q^{\sigma}\le1+(e-1)\frac{\log q}{\log p}$, since $e^s\le1+(e-1)s$ for $0\le s\le1$. Using Mertens' theorem
$\sum_{q<p}(\log q)/q\ll\log p$ and \eqref{eq:mertens},
\[
\sum_{\substack{b'>B^{1/2}/p\\P^+(b')<p}}\frac{\mu^2(b')h(b')}{b'}
\le\Big(\frac{B^{1/2}}{p}\Big)^{-\sigma}\prod_{q<p}\Big(1+\frac{h(q)q^{\sigma}}{q}\Big)
\ll(\log p)^{\kappa}\exp\Big(-\frac{L}{2\log p}\Big).
\]
So these $b$ contribute $\ll\sum_{p\le B}p^{-1}(\log p)^{\kappa-2}e^{-L/(2\log p)}$. On $e^k<p\le e^{k+1}$ we have
$\sum1/p\ll1/k$ and $(\log p)^{\kappa-2}\le k^{\kappa-2}$, so this is
\[
\ll\sum_{1\le k\le L}k^{\kappa-3}e^{-L/(2(k+1))}+e^{-L/2}.
\]
The terms with $k\ge L/4$ give $\ll L\cdot L^{\kappa-3}=L^{\kappa-2}$. For $k<L/4$ we use $k+1\le2k$ and $e^{-s}\le2s^{-2}$,
so that $e^{-L/(2(k+1))}\le e^{-L/(4k)}\le32k^2L^{-2}$; these terms give $\ll L^{-2}\sum_{k<L/4}k^{\kappa-1}\ll L^{\kappa-2}$.

Hence $\Sigma'\ll_\eta(\log X)^{\kappa-2}$ and $\Sigma\ll_\eta H(\log X)^{\kappa-1}$.
\end{proof}

\subsection{General moduli: reduction to squarefree moduli}
\begin{lemma}\label{thm:B}
Let $0<\eta<\frac12$. There is $C=C(\eta)$ such that for all non-zero integers $a,u$, all sufficiently large $X$ and
all $X^{1/2+\eta}\le H\le X$,
\[
\sum_{\substack{X<c\le X+H\\(c,au)=1}}\frac{\abs{S(a\ov u^{\,2},1;c)}}{\sqrt c}\le C\,H(\log X)^{\kappa-1}.
\]
\end{lemma}

\begin{proof}
Write $c=sm$, where $m$ is the squarefull part of $c$ (the product of the prime powers $p^l\parallel c$ with $l\ge2$).
Then $s$ is squarefree and $(s,m)=1$. By \eqref{eq:split} and \eqref{eq:weil},
\[
\frac{\abs{S(A,1;c)}}{\sqrt c}=\frac{\abs{S(A\ov m^{\,2},1;s)}}{\sqrt s}\cdot\frac{\abs{S(A\ov s^{\,2},1;m)}}{\sqrt m}
\le\tau(m)\,\frac{\abs{S(a\,\ov{um}^{\,2},1;s)}}{\sqrt s},\qquad A=a\ov u^{\,2},
\]
where the factor at $m$ is bounded by \eqref{eq:weil}, since $(A\ov s^{\,2},m)=1$. Here $\ov u$, the inverse of $u$
modulo $c$, reduces to the inverse of $u$ modulo $s$, so that $A\ov m^{\,2}\equiv a\,\ov{um}^{\,2}\pmod s$. Moreover
$(s,aum)=1$, by $(c,au)=1$ and $(s,m)=1$. Let $M=X^{\eta}$.

\textit{The $c$ with $m\le M$.} For fixed $m$, $s$ runs over $(X/m,(X+H)/m]$, of length $H/m\ge(X/m)^{1/2}$.
Proposition \ref{prop:sqfree}, with $\frac12$ in place of $\eta$ and $um$ in place of $u$, and
$\log(X/m)\ge\frac12\log X$ give the bound
\[
\ll\sum_{m\le M}\tau(m)\frac Hm(\log X)^{\kappa-1}\ll H(\log X)^{\kappa-1},
\]
since $\sum\tau(m)/m$ over squarefull $m$ converges.

\textit{The $c$ with $m>M$.} Here $\abs{S(A,1;c)}/\sqrt c\le\tau(c)\ll X^{\eta/4}$, and the number of such $c$ is at most $\sum_{m>M}(H/m+1)\ll HM^{-1/2}+X^{1/2}$, the
sums running over squarefull $m\le2X$. As $H\ge X^{1/2+\eta}$, these $c$ contribute
$\ll X^{\eta/4}(HX^{-\eta/2}+X^{1/2})\ll HX^{-\eta/4}$.
\end{proof}

\section{A bound for the smoothed sum via the Kuznetsov formula}
\subsection{The Kuznetsov formula}
Let $\{u_j\}$ be an orthonormal basis of Maass cusp forms for $\mathrm{SL}_2(\Z)$, with Laplace eigenvalues
$\frac14+t_j^2$, $t_j>0$, and Fourier coefficients $\rho_j(n)$, and let $\rho(n,t)$ be the Fourier coefficients of the
Eisenstein series $E(z,\frac12+it)$; we normalize them as in Deshouillers--Iwaniec [2]. For a smooth $\varphi$ with
compact support in $(0,\infty)$ define the Bessel transforms
\[
\hat\varphi(t)=\frac{\pi i}{2\sinh(\pi t)}\int_0^\infty\big(J_{2it}(y)-J_{-2it}(y)\big)\varphi(y)\,\frac{dy}{y},
\qquad
\dot\varphi(k)=\int_0^\infty J_{k-1}(y)\varphi(y)\,\frac{dy}{y},
\]
where $J_\nu$ is the Bessel function of the first kind of order $\nu\in\mathbb{C}$, given for $y>0$ by
\begin{equation}\label{eq:besselJ}
J_\nu(y)=\sum_{k\ge0}\frac{(-1)^k}{k!\,\Gamma(\nu+k+1)}\Big(\frac y2\Big)^{\nu+2k}
\end{equation}
(see [14, \S3.1]).

\begin{lemma}[Kuznetsov formula; {[2, Thm.~1]} with $q=1$, see also {[4, Thm.~16.3]}]\label{lem:kuz}
Let $m,n\ge1$ and let $\varphi$ be smooth with compact support in $(0,\infty)$. Then
\[
\sum_{c\ge1}\frac{S(m,n;c)}{c}\,\varphi\Big(\frac{4\pi\sqrt{mn}}{c}\Big)=\mathcal M+\mathcal E+\mathcal H,
\]
where, with absolute constants $\gamma_1,\gamma_2$ that depend only on the normalization,
\begin{gather*}
\mathcal M=\gamma_1\sum_j\frac{\ov{\rho_j(m)}\rho_j(n)}{\cosh(\pi t_j)}\hat\varphi(t_j),\qquad
\mathcal E=\gamma_2\int_{-\infty}^{\infty}\frac{\ov{\rho(m,t)}\rho(n,t)}{\cosh(\pi t)}\hat\varphi(t)\,dt,\\
\mathcal H=\sum_{\substack{k\ge2\\k\ \mathrm{even}}}c_k(m,n)\,\dot\varphi(k),
\end{gather*}
and $\abs{c_k(m,n)}\ll_{m,n}k$.
\end{lemma}

The bound for $c_k(m,n)$ follows from the Petersson formula. Up to an absolute constant,
$c_k(m,n)=i^k(k-1)\Delta_k(m,n)$, where $\Delta_k(m,n)=\Gamma(k-1)(4\pi\sqrt{mn})^{1-k}\sum_f\ov{a_f(m)}a_f(n)$, the sum running over an orthonormal basis
of cusp forms of weight $k$. By Cauchy--Schwarz $\abs{\Delta_k(m,n)}^2\le\Delta_k(m,m)\Delta_k(n,n)$, and
$\Delta_k(n,n)=1+2\pi i^{-k}\sum_cS(n,n;c)c^{-1}J_{k-1}(4\pi n/c)\ll_n1$ by \eqref{eq:weil} and
$\abs{J_{k-1}(y)}\le\min(1,(y/2)^{k-1}/\Gamma(k))$.

\begin{lemma}\label{lem:spectral}
\begin{enumerate}[label=(\alph*)]
\item $t_j\ge1$ for all $j$.
\item For $n\ge1$ and $K\ge1$, $\sum_{t_j\le K}\abs{\rho_j(n)}^2/\cosh(\pi t_j)\ll_nK^2$.
\item For real $t$, $\abs{\rho(n,t)}^2/\cosh(\pi t)\ll\tau(n)^2\abs{\zeta(1+2it)}^{-2}\ll_n\min(1,t^2)\log^2(2+\abs t)$.
\end{enumerate}
\end{lemma}

\begin{proof}
(a) $\mathrm{SL}_2(\Z)$ has no exceptional eigenvalues; in fact $\frac14+t_1^2>91$, so $t_1>9$.
(b) This is the large sieve inequality [2, Thm.~2] with $q=1$, applied to a single coefficient: the left side is
$\ll_\varepsilon K^2+n^{1+\varepsilon}$.
(c) Up to a constant factor that depends on the normalization, the coefficients of $E(z,\frac12+it)$ are
$\pi^{1/2+it}n^{-it}\sigma_{2it}(n)/(\Gamma(\frac12+it)\zeta(1+2it))$, and $\abs{\Gamma(\frac12+it)}^2=\pi/\cosh(\pi t)$.
This gives the first bound. For the second, $\abs{\zeta(1+2it)}^{-1}\ll\log(2+\abs t)$ for $\abs t\ge1$ [13, (3.6.5)],
and $\zeta(1+2it)$ has a simple pole at $t=0$, so $\abs{\zeta(1+2it)}^{-1}\ll\abs t$ for $\abs t\le1$.
\end{proof}

\subsection{Estimates for the Bessel transforms of the smooth weight}
Fix $m,n\ge1$ and put $a=4\pi\sqrt{mn}$. Let $x\ge3a$ and $1\le T\le x/3$, and let
$\psi\colon(0,\infty)\to[0,1]$ be smooth, equal to $1$ on $[x,2x]$ and to $0$ outside $[x-T,2x+T]$, monotone on
$[x-T,x]$ and on $[2x,2x+T]$, with $\psi^{(r)}\ll_rT^{-r}$ for all $r$. Put
\[
\varphi(y)=\psi(a/y),\qquad\eta=\frac Tx,
\]
so that $\varphi(4\pi\sqrt{mn}/c)=\psi(c)$.

\begin{lemma}\label{lem:bessel}
For every integer $A\ge1$:
\begin{enumerate}[label=(\alph*)]
\item $\abs{\hat\varphi(t)}\ll_A\abs t^{-3/2}\min\big(1,(\eta\abs t)^{-A}\big)$ for $\abs t\ge1$;
\item $\abs{\hat\varphi(t)}\ll\min(\log x,\abs t^{-1})$ for $0<\abs t\le1$;
\item $\abs{\dot\varphi(k)}\le2\cdot4^{1-k}/\Gamma(k)$ for $k\ge2$.
\end{enumerate}
The implied constants do not depend on $x$, $T$, $m$, $n$.
\end{lemma}

\begin{proof}
Put $\Phi(u)=\varphi(e^u)=\psi(ae^{-u})$. Then $\Phi$ is supported in $[u_0,u_1]$,
where $e^{u_0}=a/(2x+T)$ and $e^{u_1}=a/(x-T)\le3a/(2x)\le\frac12$, and $u_1-u_0\le\log\frac72<2$. Moreover:
\begin{enumerate}[label=($\Phi$\arabic*)]
\item $0\le\Phi\le1$ and $\int\abs{\Phi'}\,du\le2$, since $\Phi$ is monotone on each of its two transition intervals;
\item for $\ell\ge1$, $\Phi^{(\ell)}$ vanishes outside the two transition intervals, whose total length is
$\log\frac{x}{x-T}+\log\frac{2x+T}{2x}\le3\eta$, and $\Phi^{(\ell)}\ll_\ell\eta^{-\ell}$; indeed
$(d/du)^\ell\psi(ae^{-u})$ is a combination of the terms $c^r\psi^{(r)}(c)\ll_r(3x/T)^r$, $r\le\ell$, at $c=ae^{-u}$.
\end{enumerate}
Let $M(s)=\int\Phi(u)e^{su}\,du=\int_0^\infty\varphi(y)y^{s}\,dy/y$ be the Mellin transform. For integers $k\ge0$, real
$t\ne0$ and $j\ge1$, integrating by parts $j$ times and using ($\Phi$1), ($\Phi$2) and $\eta\le1$ gives
\begin{equation}\label{eq:mellin}
\abs{M(2k+2it)}\le(2\abs t)^{-j}\int\abs{(\Phi(u)e^{2ku})^{(j)}}\,du\ll_j(1+2k)^je^{2ku_1}\,\abs t^{-1}(\eta\abs t)^{1-j}.
\end{equation}
For $j=1$ the integral is at most $e^{2ku_1}(2+4k)$; for $j\ge2$ expand by Leibniz' rule. Also, trivially,
$\abs{M(2k+2it)}\le2e^{2ku_1}$.

(a) Insert the power series \eqref{eq:besselJ}:
\[
\int_0^\infty J_{\pm2it}(y)\varphi(y)\frac{dy}{y}=\sum_{k\ge0}\frac{(-1)^k\,2^{\mp2it-2k}M(2k\pm2it)}{k!\,\Gamma(k+1\pm2it)}.
\]
Since $\abs{\Gamma(k+1\pm2it)}\ge k!\,\abs{\Gamma(1+2it)}$ and $e^{2ku_1}\le4^{-k}$, \eqref{eq:mellin} with $j=1$ and
with $j=A+1$ gives
\[
\Big|\int_0^\infty J_{\pm2it}(y)\varphi(y)\frac{dy}{y}\Big|\ll_A\frac{\abs t^{-1}\min(1,(\eta\abs t)^{-A})}{\abs{\Gamma(1+2it)}}
\sum_{k\ge0}\frac{(1+2k)^{A+1}}{16^k(k!)^2}.
\]
Finally $\abs{\Gamma(1+2it)}^{-2}=\sinh(2\pi\abs t)/(2\pi\abs t)$, so that for $\abs t\ge1$
\[
\frac{\pi}{\abs{\sinh\pi t}}\,\frac1{\abs{\Gamma(1+2it)}}=\Big(\frac{\pi\coth(\pi\abs t)}{\abs t}\Big)^{1/2}\le\frac2{\abs t^{1/2}}.
\]

(b) Put
\[
G(\tau)=\sum_{k\ge0}\frac{(-1)^k\,2^{-2i\tau-2k}M(2k+2i\tau)}{k!\,\Gamma(k+1+2i\tau)},
\qquad\text{so that}\qquad
\hat\varphi(t)=\frac{\pi i}{2\sinh\pi t}\big(G(t)-G(-t)\big).
\]
Let $\abs\tau\le1$. Then $\abs{\Gamma(k+1+2i\tau)}\ge c_0\,k!$ with an absolute constant $c_0>0$, and
\begin{gather*}
\abs{M(2k+2i\tau)}\le2\cdot4^{-k},\qquad
\Big|\frac{d}{d\tau}\,\frac1{\Gamma(k+1+2i\tau)}\Big|\ll\frac{\log(k+2)}{k!},\\
\abs{\partial_\tau M(2k+2i\tau)}\le2\max(\abs{u_0},\abs{u_1})\int\Phi(u)e^{2ku}\,du\ll4^{-k}\log x.
\end{gather*}
Hence $\abs{G(\tau)}\ll1$ and $\abs{G'(\tau)}\ll\log x$, so that $\abs{G(t)-G(-t)}\ll\min(1,\abs t\log x)$. Since
$\abs{\sinh\pi t}\ge\pi\abs t$, (b) follows.

(c) We have $\abs{J_{k-1}(y)}\le(y/2)^{k-1}/\Gamma(k)$ for $y\ge0$ [14, \S3.31], and $y\le e^{u_1}\le\frac12$ on the
support of $\varphi$. Therefore
\[
\abs{\dot\varphi(k)}\le\frac{4^{1-k}}{\Gamma(k)}\int_0^\infty\varphi(y)\,\frac{dy}{y}
=\frac{4^{1-k}}{\Gamma(k)}\int\Phi(u)\,du\le\frac{2\cdot4^{1-k}}{\Gamma(k)}.
\]
\end{proof}

\subsection{Proof of the bound \texorpdfstring{$(x/T)^{1/2}$}{(x/T)\^{}(1/2)}}
\begin{proposition}\label{prop:smooth}
Let $m,n\ge1$ be fixed. For $x\ge3a$ and $1\le T\le x/3$, with $\psi$ as in \S4.2,
\[
\sum_{c\ge1}\frac{S(m,n;c)}{c}\,\psi(c)\ll_{m,n}\Big(\frac xT\Big)^{1/2}.
\]
\end{proposition}

\begin{proof}
Apply Lemma \ref{lem:kuz} to $\varphi$, and write $\nu_j(n)=\abs{\rho_j(n)}^2/\cosh(\pi t_j)$.

\textit{Maass forms.} By $\abs{\ov{\rho_j(m)}\rho_j(n)}\le\frac12(\abs{\rho_j(m)}^2+\abs{\rho_j(n)}^2)$, Lemma
\ref{lem:spectral}(a), (b) and Lemma \ref{lem:bessel}(a) with $A=1$, splitting the $t_j$ into ranges $K<t_j\le2K$,
\begin{align*}
\abs{\mathcal M}&\ll\sum_{K=2^r\ge1}\ \sum_{K<t_j\le2K}\big(\nu_j(m)+\nu_j(n)\big)\abs{\hat\varphi(t_j)}\\
&\ll_{m,n}\sum_{K=2^r\ge1}K^2\cdot K^{-3/2}\min\big(1,(\eta K)^{-1}\big)\ll\eta^{-1/2}.
\end{align*}
\textit{Eisenstein series.} By Lemma \ref{lem:spectral}(c) and Lemma \ref{lem:bessel}(a), (b),
\[
\abs{\mathcal E}\ll_{m,n}\int_{\abs t\le1}t^2\abs t^{-1}\,dt+\int_{\abs t\ge1}\log^2(2+\abs t)\,\abs t^{-3/2}\,dt\ll1.
\]
The factor $\log x$ of Lemma \ref{lem:bessel}(b) is harmless because of the zero of $1/\zeta(1+2it)$ at $t=0$.

\textit{Holomorphic forms.} By Lemma \ref{lem:kuz} and Lemma \ref{lem:bessel}(c),
\[
\abs{\mathcal H}\ll_{m,n}\sum_{k\ge2}\frac{k\,4^{1-k}}{\Gamma(k)}\ll1.
\]

As $\eta\le\frac13$, the total is $\ll\eta^{-1/2}=(x/T)^{1/2}$.
\end{proof}

\section{Proof of Theorem A}
\subsection{The contribution of the moduli near \texorpdfstring{$x$ and $2x$}{x and 2x}}
\begin{lemma}\label{lem:edge}
Let $m,n\ge1$ be fixed and $0<\eta<\frac14$. For $x^{1/2+\eta}\le T\le x/3$,
\[
\sum_{x-T<c\le x+T}\frac{\abs{S(m,n;c)}}{c}\ll_{m,n,\eta}\frac{T}{\sqrt x}(\log x)^{\kappa-1}.
\]
\end{lemma}

\begin{proof}
Write $c=c_1c_2$, where every prime factor of $c_1$ divides $mn$ and $(c_2,mn)=1$. By \eqref{eq:twisted} and
\eqref{eq:move},
\[
S(m,n;c)=S(m\ov{c_2},n\ov{c_2};c_1)\cdot S(mn\,\ov{c_1}^{\,2},1;c_2).
\]
By \eqref{eq:weil} the absolute value of the first factor is at most $\tau(c_1)(m,n)^{1/2}c_1^{1/2}$. Since $c\ge2x/3$,
\[
\frac{\abs{S(m,n;c)}}{c}\le\frac{2\tau(c_1)(m,n)^{1/2}}{\sqrt x}\cdot\frac{\abs{S(mn\,\ov{c_1}^{\,2},1;c_2)}}{\sqrt{c_2}}.
\]

\textit{The $c$ with $c_1\le x^{\eta}$.} For fixed $c_1$, the variable $c_2$ runs over an interval of length
$H'=2T/c_1$ with left end point $X'=(x-T)/c_1$. Here $H'\le X'$ because $T\le x/3$, and
\[
\frac{H'}{X'^{1/2+\eta/2}}\ge\frac{2x^{1/2+\eta}c_1^{-1}}{(x/c_1)^{1/2+\eta/2}}=2x^{\eta/2}c_1^{-1/2+\eta/2}\ge2x^{\eta^2/2}\ge1.
\]
So Lemma \ref{thm:B} applies, with $\eta/2$ in place of $\eta$, $a=mn$ and $u=c_1$, and the sum over $c_2$ is
$\ll(T/c_1)(\log x)^{\kappa-1}$. Summing over $c_1$, using $\sum_{c_1\mid(mn)^\infty}\tau(c_1)/c_1<\infty$, gives the
claimed bound.

\textit{The $c$ with $c_1>x^{\eta}$.} For these $c$ we apply \eqref{eq:weil} to $S(m,n;c)$ directly. Since
$c\ge2x/3$ and $\tau(c)\ll x^{\eta/4}$,
\[
\frac{\abs{S(m,n;c)}}{c}\le\frac{\tau(c)(m,n)^{1/2}}{\sqrt c}\ll x^{-1/2+\eta/4}.
\]
There are $\ll(\log x)^{\omega(mn)}$ integers $c_1\le2x$ composed of primes dividing $mn$, and each of them with
$c_1>x^\eta$ has at most $2T/c_1+1\le2Tx^{-\eta}+1$ multiples in the interval. Hence these $c$ contribute
\[
\ll x^{-1/2+\eta/4}(Tx^{-\eta}+1)(\log x)^{\omega(mn)}\ll Tx^{-1/2-\eta/2},
\]
where we used $T\ge x^{1/2+\eta}$ in the last step. This is smaller than the claimed bound.
\end{proof}

\subsection{Completion of the proof}
\begin{proposition}\label{prop:dyadic}
Let $m,n\ge1$ be fixed. For large $x$ and $x^{2/3}\le T\le x/6$,
\[
\sum_{x\le c<2x}\frac{S(m,n;c)}{c}\ll_{m,n}\Big(\frac xT\Big)^{1/2}+\frac{T}{\sqrt x}(\log x)^{\kappa-1}.
\]
\end{proposition}

\begin{proof}
Take $\psi$ as in \S4.2. Since $\psi=1$ on $[x,2x]$ and $\psi=0$ outside $[x-T,2x+T]$,
\[
\Big|\sum_{x\le c<2x}\frac{S(m,n;c)}{c}-\sum_{c}\frac{S(m,n;c)}{c}\psi(c)\Big|
\le\sum_{x-T<c\le x+T}\frac{\abs{S(m,n;c)}}{c}+\sum_{2x-T<c\le2x+T}\frac{\abs{S(m,n;c)}}{c}.
\]
Bound the smoothed sum by Proposition \ref{prop:smooth}, and the two sums on the right by Lemma \ref{lem:edge} with
$\eta=\frac1{12}$, at $x$ and at $2x$.
\end{proof}

\begin{theorem}[Theorem A]\label{thm:A}
For fixed $m,n\ge1$,
\[
\sum_{c\le x}\frac{S(m,n;c)}{c}\ll_{m,n}x^{1/6}(\log x)^{\frac{\kappa-1}{3}}.
\]
\end{theorem}

\begin{proof}
For large $y$ take $T=y^{2/3}(\log y)^{2(1-\kappa)/3}\in[y^{2/3},y/6]$, and apply Proposition \ref{prop:dyadic}
with $y$ in place of $x$. Both terms on the right-hand side, $(y/T)^{1/2}$ and $Ty^{-1/2}(\log y)^{\kappa-1}$, are
then equal to $y^{1/6}(\log y)^{(\kappa-1)/3}$, so
\[
\sum_{y\le c<2y}\frac{S(m,n;c)}{c}\ll_{m,n}y^{1/6}(\log y)^{(\kappa-1)/3}\le y^{1/6}.
\]
Let $y_0=y_0(m,n)$ be such that this holds for $y\ge y_0$.

Now let $x$ be large. Apart from the term $c=x$ (if $x$ is an integer), which is $\ll\tau(x)x^{-1/2}\ll1$ by
\eqref{eq:weil}, the integers $c\in[1,x)$ are covered by the disjoint intervals $[y_k,2y_k)$ with $y_k=x/2^k$, $k\ge1$. We split the blocks according to the size of $y_k$.

For the blocks with $y_k\ge x^{1/2}$ we have $\log y_k\ge\frac12\log x$. Since the exponent $(\kappa-1)/3$ is negative,
this gives $(\log y_k)^{(\kappa-1)/3}\le2^{(1-\kappa)/3}(\log x)^{(\kappa-1)/3}$, and these blocks contribute
\[
\ll_{m,n}(\log x)^{(\kappa-1)/3}\sum_{k\ge1}\Big(\frac{x}{2^k}\Big)^{1/6}
=\frac{x^{1/6}(\log x)^{(\kappa-1)/3}}{2^{1/6}-1}.
\]
For the blocks with $y_0\le y_k<x^{1/2}$ we only use the bound $y_k^{1/6}$, and they contribute
$\ll_{m,n}\sum_{y_k<x^{1/2}}y_k^{1/6}\ll x^{1/12}$. The blocks with $y_k<y_0$ lie in $[1,2y_0)$ and contribute $O_{m,n}(1)$. Since
$x^{1/12}=o\big(x^{1/6}(\log x)^{(\kappa-1)/3}\big)$, the theorem follows.

The splitting at $x^{1/2}$ is needed because $(\log y)^{(\kappa-1)/3}$ increases as $y$ decreases. For the blocks
that carry the main contribution, $\log y_k$ is comparable to $\log x$, so the saving $(\log x)^{(\kappa-1)/3}$ is lost
only up to a constant factor. The remaining blocks are short enough that the bound $y^{1/6}$ suffices for them.
\end{proof}

\section*{Acknowledgements}
This work is partially supported by the JSPS, KAKENHI Grant Number 24K06697. Corrections and comments are welcome.

\section*{Declaration of AI use}
The author used Claude (Anthropic) for literature search and for discussing and checking the arguments. The author
takes full responsibility for the content of the paper.

\renewcommand{\refname}{References}

\bigskip
\noindent{\small Keiju Sono\\
Kanto Gakuin University, Kanazawa, Yokohama, Kanagawa, Japan\\
\emph{E-mail address:} \texttt{sono@kanto-gakuin.ac.jp}\par}


\begin{thebibliography}{99}
\small
\bibitem{De} P. Deligne, La conjecture de Weil. II, Inst. Hautes \'Etudes Sci. Publ. Math. 52 (1980), 137--252.
\bibitem{DI} J.-M. Deshouillers, H. Iwaniec, Kloosterman sums and Fourier coefficients of cusp forms, Invent. Math. 70 (1982/83), no.~2, 219--288.
\bibitem{FM} É. Fouvry, Ph. Michel, Sommes de modules de sommes d'exponentielles, Pacific J. Math. 209 (2003), no.~2, 261--288.
\bibitem{IK} H. Iwaniec, E. Kowalski, Analytic Number Theory, Amer. Math. Soc. Colloq. Publ., vol. 53, Amer. Math. Soc., Providence, RI, 2004.
\bibitem{Ka} N. M. Katz, Gauss Sums, Kloosterman Sums, and Monodromy Groups, Ann. of Math. Stud., vol. 116, Princeton Univ. Press, Princeton, NJ, 1988.
\bibitem{Ku} N. V. Kuznetsov, Petersson's conjecture for cusp forms of weight zero and Linnik's conjecture. Sums of Kloosterman sums, Mat. Sb. (N.S.) 111(153) (1980), no.~3, 334--383.
\bibitem{Li} Yu. V. Linnik, Additive problems and eigenvalues of the modular operators, in: Proc. Internat. Congr. Mathematicians (Stockholm, 1962), Inst. Mittag-Leffler, Djursholm, 1963, pp. 270--284.
\bibitem{Lo} G. G. Lorentz, Approximation of Functions, Holt, Rinehart and Winston, New York, 1966.
\bibitem{ST} P. Sarnak, J. Tsimerman, On Linnik and Selberg's conjecture about sums of Kloosterman sums, in: Algebra, Arithmetic, and Geometry: in Honor of Yu.~I. Manin, Vol. II, Progr. Math., vol. 270, Birkhäuser, Boston, MA, 2009.
\bibitem{Se} A. Selberg, On the estimation of Fourier coefficients of modular forms, in: Theory of Numbers, Proc. Sympos. Pure Math., vol. 8, Amer. Math. Soc., Providence, RI, 1965, pp. 1--15.
\bibitem{Sh} P. Shiu, A Brun--Titchmarsh theorem for multiplicative functions, J. Reine Angew. Math. 313 (1980), 161--170.
\bibitem{St} R. S. Steiner, On a twisted version of Linnik and Selberg's conjecture on sums of Kloosterman sums, Mathematika 65 (2019), no.~2, 437--474, arXiv:1707.02113.
\bibitem{Ti} E. C. Titchmarsh, The Theory of the Riemann Zeta-Function, 2nd ed., revised by D. R. Heath-Brown, Oxford Univ. Press, Oxford, 1986.
\bibitem{Wa} G. N. Watson, A Treatise on the Theory of Bessel Functions, 2nd ed., Cambridge Univ. Press, Cambridge, 1944.
\bibitem{We} A. Weil, On some exponential sums, Proc. Nat. Acad. Sci. U.S.A. 34 (1948), 204--207.
\bibitem{Xi} P. Xi, Horizontal moments of Kloosterman sums and a density version of sieves, preprint (2026), arXiv:2610.11083.
\end{thebibliography}
\end{document}